\documentclass[11pt,a4paper]{amsart}
\usepackage[T1]{fontenc}
\usepackage[utf8]{inputenc}
\usepackage{lmodern,microtype,mathtools,amssymb,enumitem}

\usepackage[left=2cm, right=2cm, top=2cm, bottom=2cm]{geometry}

\usepackage{xcolor}
\usepackage[numbers, sort&compress]{natbib}
\usepackage[colorlinks=true,linkcolor=blue,citecolor=blue,urlcolor=blue]{hyperref}

\usepackage{todonotes}
\setuptodonotes{
  bordercolor=orange,
  textcolor=black,
  linecolor=orange,
  inline,
  figwidth=\linewidth
}

\hypersetup{pdftitle={Normalized solutions of Schr\"odinger equations with general singular nonlinearities},pdfauthor={Bartosz Bieganowski, Daniel Strzelecki}}

\numberwithin{equation}{section}
\newtheorem{theorem}{Theorem}[section]
\newtheorem{proposition}[theorem]{Proposition}
\newtheorem{lemma}[theorem]{Lemma}
\newtheorem{corollary}[theorem]{Corollary}
\theoremstyle{definition}
\newtheorem{definition}[theorem]{Definition}
\newtheorem{remark}[theorem]{Remark}
\newtheorem{example}[theorem]{Example}

\newcommand{\R}{\mathbb R}
\newcommand{\cS}{\mathcal S}

\newcommand{\cD}{\mathcal D}
\newcommand{\A}{\mathcal A}
\newcommand{\E}{\mathcal E}
\newcommand{\J}{\mathcal J}
\newcommand{\K}{\mathcal K}
\newcommand{\F}{\mathcal F}
\newcommand{\Sg}{\mathcal H}
\newcommand{\Dg}{\mathfrak g}
\newcommand{\dx}{\,dx}
\newcommand{\ds}{\,ds}
\newcommand{\dd}{\,d}
\newcommand{\norm}[1]{\left\|#1\right\|}
\newcommand{\ip}[2]{\langle #1,#2\rangle}
\newcommand{\wm}{w_{\tau(m)}}
\DeclareMathOperator{\supp}{supp}
\allowdisplaybreaks[2]

\title[Normalized solutions with singular nonlinearities]{Normalized solutions of Schr\"odinger equations with general singular nonlinearities}
\author[B. Bieganowski]{Bartosz Bieganowski}
\address[B. Bieganowski]{\newline\indent
	Faculty of Mathematics, Informatics and Mechanics, \newline\indent
	University of Warsaw, \newline\indent
	ul. Banacha 2, 02-097 Warsaw, Poland}
\email{\href{mailto:bartoszb@mimuw.edu.pl}{bartoszb@mimuw.edu.pl}}

\author[D. Strzelecki]{Daniel Strzelecki}
\address[D. Strzelecki]{\newline\indent
Faculty of Mathematics and Computer Science, \newline\indent Nicolaus Copernicus University, \newline\indent ul. Chopina 12/18, 87-100 Toruń, Poland}
\email{\href{mailto:danio@mat.umk.pl}{danio@mat.umk.pl}}
\date{\today}

\begin{document}
\begin{abstract}
We study positive solutions of
\[
 -\Delta u+(V(x)+\lambda)u=f(x,u)+g(x,u)\quad\text{in }\R^N,\qquad \int_{\R^N}u^2\dx=m,
\]
$N\geq3$, where $\lambda$ is an unknown Lagrange multiplier, $f$ is regular at $u=0$ with at most critical growth and no sign condition, and $g$ is singular at $u=0$ like $u^{-\gamma-1}$, $\gamma>0$, but need not be homogeneous; finite sums of singular terms with different exponents and coefficients are admitted. The energy is not differentiable and may be unbounded from below on the mass sphere, so we minimize it on the mass ball intersected with a sublevel set of the quadratic form, where it is strongly convex. For every sufficiently small $m$ this gives exactly one solution with $\|u\|_{H^1}\leq C\sqrt m$. The frequency is continuous and strictly decreasing in $m$, and the energy of the solution is strictly convex in $m$ with derivative $-\lambda/2$. As $m\to0^+$, the solution approaches an explicit profile given by $g(x,u)=\lambda u$; for asymptotically homogeneous singularities, the normalized solutions converge to a profile determined by the strongest singular term. For $g(x,u)=\A(x)u^{-\gamma-1}$ every $\gamma>0$ is admissible, provided $\A$ is locally H\"older continuous and $\A^{1/(\gamma+2)}\in H^1(\R^N)$.

\end{abstract}
\maketitle

\section{Introduction}

We are interested in positive solutions to the problem
\begin{equation}\label{problem}
 \begin{cases}
 -\Delta u+(V(x)+\lambda)u=f(x,u)+g(x,u)&\text{in }\R^N,\\[2pt]
 u>0,\qquad \displaystyle\int_{\R^N}u^2\dx=m,
 \end{cases}
\end{equation}
where $N\geq3$, the mass $m>0$ is prescribed, and $\lambda\in\R$ is unknown and arises as a Lagrange multiplier. Solutions of this type are called \emph{normalized solutions}. The term $f$ is regular at $u=0$ and has at most critical growth, while $g$ is \emph{singular} at $u=0$. The model example is
\[
 g(x,u)=\A(x)u^{-\gamma-1},\qquad \gamma>0,
\]
with a nonnegative coefficient $\A$.

Problem \eqref{problem} arises in the search for standing waves $\Psi(t,x)=e^{i\lambda t}u(x)$ of the nonlinear Schr\"odinger equation
\[
 i\partial_t\Psi=-\Delta\Psi+V(x)\Psi-\bigl(f(x,|\Psi|)+g(x,|\Psi|)\bigr)\frac{\Psi}{|\Psi|}.
\]
Multiplying this equation by $\overline\Psi$, integrating and taking the imaginary part, one checks that, at least formally, the $L^2$ norm of $\Psi(t,\cdot)$ does not depend on $t$. This is the reason why it is natural to prescribe the mass $m$ rather than the frequency $\lambda$. In this paper we study only the stationary problem, and no well-posedness result for the evolution equation is used. Inverse powers of $u$ appear also in the Lichnerowicz equation of the Einstein--scalar field theory, which contains the term $u^{-2^*-1}$ \cite{BDS,BDSS}, and in classical singular Dirichlet problems \cite{CRT,LM,MR4707367}.

Normalized solutions of Schr\"odinger equations have been studied intensively in recent years. Our approach builds on the method of Bieganowski and Mederski \cite{BM} which relies on the minimization of the energy functional on the $L^2$-ball. More precisely, there the energy is minimized on the set $\{\norm{u}_2^2\leq m\}$ intersected with a Nehari--Poho\v{z}aev constraint, and it is shown that the minimizer has mass exactly $m$. A related idea, namely local minimization on the mass sphere intersected with a ball for the gradient norm, was used for Sobolev critical problems in \cite{Soave,JJLV}; see also \cite{BBJV}. Mederski and Schino \cite{MS} obtained normalized solutions in the strongly sublinear regime, including logarithmic nonlinearities; the behaviour at zero considered there is different and does not include positive inverse powers.

Much less is known when the nonlinearity is singular at $u=0$. Chen, Chang and Zhou \cite{CCZ} considered the weak singularity $u^{-r}$, $0<r<1$, on bounded domains with Dirichlet boundary conditions, together with a Sobolev-subcritical power, and found solutions of small mass by regularization. A regularized $p(x)$-Laplacian Dirichlet problem with a singular term and a modular constraint is treated in \cite{Avci}. For a fixed frequency, singular problems have a long history. Classical results on bounded domains include \cite{CRT,LM}; uniqueness is studied, e.g., in \cite{CS}; entire solutions in $\R^N$ were obtained, for instance, in \cite{KusanoSwanson,LS}. A variational approach to strongly singular Dirichlet problems was developed in \cite{CD}, see also \cite{SunZhang}. For fixed-frequency equations with an inverse-power term on manifolds we refer to \cite{BDS,BDSS}.

Problem \eqref{problem} combines several difficulties. First, the part of the energy coming from $g$ is convex but may be equal to $+\infty$; for instance, it is infinite for $u=0$. Therefore the energy functional is not differentiable and the Lagrange multiplier rule cannot be applied directly. Functionals which are the sum of a $C^1$ functional and a convex lower semicontinuous functional were studied systematically by Szulkin \cite{Szulkin}. We do not use this theory; instead, we derive the necessary variational inequalities directly from minimality, using one-sided variations $u+th$, $h\geq0$, as in the fixed-frequency setting of \cite{SWL}, where the weak singularity $u^{-r}$, $0<r<1$, is considered. For strong singularities, the singular part of the energy is likewise treated as a convex lower semicontinuous functional in \cite{CD}, and in \cite{HSS},  where Brezis--Nirenberg type results and multiplicity of positive solutions were obtained for $-\Delta u=u^{-q}+\lambda u^p$ with arbitrary $q>0$ on bounded domains.
Second, $f$ may have critical growth and may be focusing. In this case the energy is unbounded from below on the mass sphere, so that a global minimizer cannot exist and a local constraint is needed. Third, we want to prove uniqueness and to describe how the solution depends on the mass, which is usually difficult for normalized solutions.

Let us explain the main idea in the model case $g(x,u)=\A(x)u^{-\gamma-1}$. For small masses one expects the frequency $\lambda$ to be large. Then the dominant terms in \eqref{problem} are $\lambda u$ and $g(x,u)$, and neglecting all other terms we arrive at the pointwise equation $g(x,w)=\lambda w$, whose solution is
\[
 w=\lambda^{-1/(\gamma+2)}\A^{1/(\gamma+2)}.
\]
These \emph{algebraic profiles} have small mass when $\lambda$ is large, and, as we show in Lemma~\ref{roots}, each of them minimizes the singular energy among nonnegative functions of the same or smaller mass. Hence, for small masses, the singular term dominates, and the Laplacian, the potential and $f$ contribute only terms of order $m$. We minimize a shifted energy on the set of nonnegative functions $u$ with $\norm{u}_2^2\leq m$ whose quadratic energy is at most a fixed multiple of $m$. On this set the energy is strongly convex, which gives existence, uniqueness and strong convergence of all minimizing sequences. The singular term pushes the minimizer onto the mass sphere, and a comparison with the algebraic profile shows that the minimizer does not touch the quadratic constraint. The Euler--Lagrange equation is then derived by hand. 

We do not assume that $g$ is homogeneous. Our assumptions cover sums of singular terms with different exponents and independent spatial coefficients (Section~\ref{sec:sums}) as well as oscillating singularities (Section~\ref{sec:examples}). We stress, however, that only singularities \emph{stronger than} $t^{-1}$ are admitted; in particular, the weak singularities $u^{-r}$, $0<r<1$, studied in \cite{CCZ} are not covered (see the comments after \eqref{G2}).

\subsection{Assumptions}

Throughout the paper we fix $\alpha\in(0,1)$ and write $2^*=2N/(N-2)$. On the potential we assume:
\begin{itemize}[leftmargin=*,itemsep=3pt]
 \item[(V)] $V\in L^\infty(\R^N)\cap C^{0,\alpha}_{\mathrm{loc}}(\R^N)$ is real-valued.
\end{itemize}
The potential may change sign. Its boundedness is all we need in the variational argument; H\"older continuity is used only to show that solutions are classical.

On the regular part $f$ we assume:
\begin{enumerate}[label=(F\arabic*),ref=F\arabic*,leftmargin=*,itemsep=3pt]
 \item\label{F1} $f:\R^N\times[0,\infty)\to\R$ is locally H\"older continuous with exponent $\alpha$, continuously differentiable with respect to the second variable, and $f(x,0)=0$;
 \item\label{F2} there are $p\in(2,2^*]$ and $L,C_f\geq0$ such that
 \[
  |\partial_t f(x,t)|\leq L+C_f\bigl(t^{p-2}+t^{2^*-2}\bigr)\qquad\text{for all }x\in\R^N,\ t\geq0.
 \]
\end{enumerate}
Condition \eqref{F2} means that near $t=0$ the function $f(x,\cdot)$ is linear up to a higher order term, with slope bounded by $L$, and that for large $t$ it grows at most like the critical power $t^{2^*-1}$. In particular,
\[
 a(x)\coloneqq\partial_tf(x,0)
\]
satisfies $|a(x)|\leq L$; this function describes the linearization of $f$ at zero and appears in the asymptotic formulas below. We impose no sign condition, no Ambrosetti--Rabinowitz condition and no monotonicity condition on $f$. For instance, $f(x,t)=\mathcal B_0(x)t+\sum_{i}\mathcal B_i(x)t^{\sigma_i-1}$ with bounded H\"older continuous coefficients of arbitrary sign and $2<\sigma_i\leq2^*$ is admissible (Example~\ref{ex:regular}).

On the singular part $g$ we assume:
\begin{enumerate}[label=(G\arabic*),ref=G\arabic*,leftmargin=*,itemsep=3pt]
 \item\label{G1} $g:\R^N\times(0,\infty)\to[0,\infty)$ is locally H\"older continuous with exponent $\alpha$, continuously differentiable with respect to the second variable, and $g(\cdot,1)\not\equiv0$;
 \item\label{G2} there are $0<\gamma_-\leq\gamma_+$ such that
 \[
  (1+\gamma_-)g(x,t)\leq-t\partial_tg(x,t)\leq(1+\gamma_+)g(x,t)\qquad\text{for all }x\in\R^N,\ t>0.
 \]
\end{enumerate}
Condition \eqref{G2} is a two-sided bound for the elasticity $t\partial_tg/g$ of $g$ with respect to $t$. Integrating it, we show in Lemma~\ref{scaling} that
\[
 b^{-1-\gamma_+}g(x,t)\leq g(x,bt)\leq b^{-1-\gamma_-}g(x,t)\qquad\text{for }b\geq1,\ t>0.
\]
Thus $g(x,\cdot)$ behaves like a power $t^{-1-\gamma}$ with $\gamma\in[\gamma_-,\gamma_+]$, but it need not be a power. Let us list the consequences of \eqref{G2} which explain its role.
\begin{itemize}[leftmargin=*,itemsep=2pt]
 \item For every $x\in\R^N$, either $g(x,t)=0$ for all $t>0$, or $g(x,t)>0$ for all $t>0$. Indeed, \eqref{G2} gives $|\partial_tg(x,t)|\leq(1+\gamma_+)g(x,t)/t$, so a zero of $g(x,\cdot)$ propagates to the whole half-line. We therefore define
 \begin{equation}\label{eq:Omega}
  \Omega\coloneqq\{x\in\R^N:\ g(x,1)>0\},
 \end{equation}
 which is a nonempty open set by \eqref{G1}. The singular term acts exactly on $\Omega$: for $x\notin\Omega$ we have $g(x,t)=0$ for \emph{every} $t>0$, not only for $t=1$.
 \item For $x\in\Omega$ and $0<t\leq1$ we have $g(x,t)\geq g(x,1)t^{-1-\gamma_-}$. Hence $g$ blows up at $t=0$ faster than $t^{-1}$. This excludes the weak singularities $t^{-r}$ with $0<r\leq1$, for which the energy defined below would be infinite for every function.
 \item For $t\geq1$ we have $g(x,t)\leq g(x,1)t^{-1-\gamma_-}$, so $g(x,\cdot)$ is integrable at infinity.
\end{itemize}
In the model case $g(x,t)=\A(x)t^{-\gamma-1}$ condition \eqref{G2} holds with $\gamma_-=\gamma_+=\gamma$, and $\Omega=\A^{-1} ( (0,\infty) )$.

Our last assumption concerns the singular term alone. As explained above, for small masses the leading balance in \eqref{problem} is $\lambda u\approx g(x,u)$. For $\tau>0$ and $x\in\Omega$, the function $t\mapsto g(x,t)/t$ is continuous and, by \eqref{G2}, strictly decreasing from $+\infty$ to $0$ on $(0,\infty)$. Hence there is exactly one $w_\tau(x)>0$ such that
\begin{equation}\label{algebraic-root}
 g\bigl(x,w_\tau(x)\bigr)=\tau\,w_\tau(x).
\end{equation}
For $x\notin\Omega$ we put $w_\tau(x)=0$. We call $w_\tau$ the \emph{algebraic profile} with frequency $\tau$. In the model case $w_\tau=\tau^{-1/(\gamma+2)}\A^{1/(\gamma+2)}$. We assume
\begin{enumerate}[label=(G\arabic*),ref=G\arabic*,leftmargin=*,itemsep=3pt]
 \setcounter{enumi}{2}
 \item\label{G3} there is $\tau_0>0$ such that $w_\tau\in H^1(\R^N)$ for all $\tau\geq\tau_0$ and
 \[
  \sup_{\tau\geq\tau_0}\frac{\norm{\nabla w_\tau}_2}{\norm{w_\tau}_2}<\infty.
 \]
\end{enumerate}
Condition \eqref{G3} is a condition on a family of explicitly given functions. It says that the algebraic profiles have finite kinetic energy and that their kinetic energy is controlled by their mass, uniformly with respect to $\tau$. In other words, the profiles do not concentrate as $\tau\to\infty$. In the model case the quotient in \eqref{G3} does not depend on $\tau$, and \eqref{G3} is equivalent to $\A^{1/(\gamma+2)}\in H^1(\R^N)$. Remark~\ref{integrability} shows that the weaker condition $\A^{1/(\gamma+2)}\in L^2(\R^N)$ is necessary for the existence of any function of finite mass and finite singular energy. Proposition~\ref{sums} verifies \eqref{G3} for sums of singular terms with independent coefficients.

\subsection{Variational setting}

We define the primitives
\[
 F(x,t)\coloneqq\int_0^tf(x,s)\ds,\qquad H(x,t)\coloneqq\int_t^\infty g(x,s)\ds .
\]
The primitive of $g$ is taken from infinity, since $\int_0^tg(x,s)\ds=\infty$ for $x\in\Omega$. By \eqref{G2}, $H(x,t)$ is finite for $t>0$, and $H(x,\cdot)$ is nonnegative, decreasing and convex. For $x\in\Omega$ we have $H(x,t)\to\infty$ as $t\to0^+$, and we put $H(x,0)=+\infty$; for $x\notin\Omega$ we have $H(x,\cdot)\equiv0$. For measurable $u\geq0$ we set
\[
 \F(u)\coloneqq\int_{\R^N}F(x,u)\dx,\qquad \Sg(u)\coloneqq\int_{\R^N}H(x,u)\dx\in[0,\infty].
\]
The \emph{singular energy} $\Sg$ is convex and $\Sg(0)=+\infty$; it penalizes functions which are small on large parts of $\Omega$. If $\Sg(u)<\infty$, then $u>0$ a.e. on $\Omega$, and the quantity
\[
 \Dg(u)\coloneqq\int_{\R^N}g(x,u)u\dx
\]
is finite (Lemma~\ref{scaling}); it describes the change of $\Sg$ under a change of amplitude, namely $\Dg(u)=-\frac{\dd}{\dd b}\Sg(b u)\big|_{b=1}$. Here and below, integrands containing $g$ are understood to vanish outside $\Omega$. The energy associated with \eqref{problem} is $\E : \{ u \in H^1 (\R^N): \ u\geq 0  \} \rightarrow \R \cup \{\infty\}$ given by
\[
 \E(u)\coloneqq\frac12Q(u)-\F(u)+\Sg(u),\qquad\text{where}\quad
 Q(u)\coloneqq\int_{\R^N}\bigl(|\nabla u|^2+V(x)u^2\bigr)\dx,
\]
and solutions of \eqref{problem} correspond formally to critical points of $\E$ on the sphere 
$$
\mathcal{S}_m := \{u \in H^1(\R^N) :\ \norm{u}_2^2=m\}.
$$
Since $\Sg$ is not differentiable, we use the following notion of solution.

\begin{definition}\label{def-solution}
A \emph{positive finite-energy weak solution} of \eqref{problem} is a pair $(\lambda,u)\in\R\times \mathcal{S}_m$ such that $u>0$ a.e., $\Sg(u)<\infty$, the integral $\int_{\R^N}g(x,u)h\dx$ converges absolutely and depends continuously on $h\in H^1(\R^N)$, and for every $h\in H^1(\R^N)$
\begin{equation}\label{weak}
 \int_{\R^N}\bigl(\nabla u\cdot\nabla h+(V+\lambda)uh\bigr)\dx
 =\int_{\R^N}f(x,u)h\dx+\int_{\R^N}g(x,u)h\dx .
\end{equation}
\end{definition}

It is convenient to shift the energy by a multiple of the mass. Let
\[
 \kappa\coloneqq1+\norm{V_-}_\infty+4L,\qquad
 q(u)\coloneqq Q(u)+\kappa\norm{u}_2^2,
\]
and denote by $q(u,v)$ the corresponding bilinear form. Then $q$ is the square of a norm equivalent to the standard norm of $H^1(\R^N)$; more precisely,
\begin{equation}\label{q-coercive}
 q(u)\geq\norm{\nabla u}_2^2+(1+4L)\norm{u}_2^2 .
\end{equation}
The shifted energy is
\[
 \J(u)\coloneqq\E(u)+\frac\kappa2\norm{u}_2^2=\frac12q(u)-\F(u)+\Sg(u).
\]
On the sphere $\cS_m$ the functionals $\J$ and $\E$ differ by the constant $\kappa m/2$, so they have the same minimizers. The shift makes the quadratic part coercive, and the summand $4L$ in $\kappa$ absorbs the linear part of $f$; this is what makes $\J$ strongly convex on the sets considered below.

For $\tau\geq\tau_0$ we have $w_\tau\in H^1(\R^N)$ by \eqref{G3}, so $q(w_\tau)<\infty$. Hence the constant
\[
 c_0\coloneqq\sup_{\tau\geq\tau_0}\frac{q(w_\tau)}{\norm{w_\tau}_2^2}
\]
is well defined. Since $V+\kappa\leq\norm{V}_\infty+\kappa$,
\[
 \frac{q(w_\tau)}{\norm{w_\tau}_2^2}
 \leq\frac{\norm{\nabla w_\tau}_2^2}{\norm{w_\tau}_2^2}+\norm{V}_\infty+\kappa
 \qquad(\tau\geq\tau_0),
\]
and the first term on the right-hand side is bounded uniformly in $\tau\geq\tau_0$ by \eqref{G3}, the constant $c_0$ is finite. On the other hand, \eqref{q-coercive} gives $c_0\geq1+4L>0$.

For $\rho>0$ let 
\begin{equation}\label{Crho}
    \mathcal C_\rho\coloneqq\{u\in H^1(\R^N):\ u\geq0,\ q(u)\leq\rho\}
\end{equation}
and
\begin{equation}
    \cD_\rho :=  \{u \in H^1(\R^N) :\ \norm{u}_2^2 \leq \rho\}.
\end{equation}

We fix a number $R>c_0+2L>0$ and consider the set
\begin{equation}\label{constraint}
 \K_m\coloneqq \mathcal{C}_{Rm} \cap \cD_m. 
\end{equation}
Both $\norm{u}_2^2$ and $q(u)$ are quadratic in $u$, so the condition $q(u)\leq Rm$ says that $u$ is not much more concentrated than the algebraic profiles; by the choice of $c_0$ and $R$, the set $\K_m$ contains the algebraic profile of mass $m$ (see \eqref{tau-of-m} below).

\subsection{Main results}

\begin{theorem}\label{main}
Assume \textup{(V)}, \eqref{F1}--\eqref{F2} and \eqref{G1}--\eqref{G3}, and fix $R>c_0+2L$. There exists $m_0>0$ such that, for every $m\in(0,m_0]$, the following statements hold.
\begin{enumerate}[label=(\roman*),leftmargin=*,itemsep=3pt]
 \item $\J$ has exactly one minimizer $u_m$ on $\K_m$, and every minimizing sequence converges to $u_m$ strongly in $H^1(\R^N)$.
 \item  $u_m\in \cS_m$ and $q(u_m)<Rm$. Moreover, $(\lambda_m,u_m)$ is a positive finite-energy weak solution of \eqref{problem}, where
 \begin{equation}\label{multiplier}
  \lambda_m=\kappa+\mu_m,\qquad
  \mu_m=\frac1m\left(\int_{\R^N}f(x,u_m)u_m\dx+\Dg(u_m)-q(u_m)\right)>0.
 \end{equation}
 Finally, $u_m\in C^{2,\alpha}_{\mathrm{loc}}(\R^N)$ and $u_m(x)>0$ for every $x\in\R^N$.
 \item $(\lambda_m,u_m)$ is the only positive finite-energy weak solution of \eqref{problem} with $q(u)\leq Rm$. Moreover, for every $v\in\K_m$,
 \begin{equation}\label{growth}
 \J(v)-\J(u_m)\geq
 \frac14q(v-u_m)+\frac{\mu_m}{2}\norm{v-u_m}_2^2
       +\frac{\mu_m}{2}\bigl(m-\norm{v}_2^2\bigr).
 \end{equation}
 In particular, $u_m$ is a strict local minimizer of $\E$ on $\{u\in \cS_m:\ u\geq0\}$.
\end{enumerate}
\end{theorem}

The solution is thus obtained by minimizing $\J$ on $\K_m$. The minimizer lies on the mass sphere and in the interior of the quadratic sublevel, so it is a local minimizer of the energy on the sphere, although the energy may be unbounded from below there. The solution $u_m$ does not depend on the choice of $R$ (Remark~\ref{R-independence}), and uniqueness holds also among nonnegative solutions (Remark~\ref{nonnegative}).

Our second result describes how the solutions depend on the mass.

\begin{theorem}\label{mass-curve}
Under the assumptions of Theorem~\ref{main}, the maps $m\mapsto u_m\in H^1(\R^N)$ and $m\mapsto\lambda_m$ are continuous on $(0,m_0]$, and $\lambda_m$ is strictly decreasing. The function $e(m)\coloneqq\E(u_m)$ is continuously differentiable on $(0,m_0)$, has a continuous left derivative at $m_0$, and
\begin{equation}\label{e-derivative}
 e'(m)=-\frac{\lambda_m}{2}.
\end{equation}
Moreover, $e$ is strictly decreasing and strictly convex.
\end{theorem}

Formula \eqref{e-derivative} is the usual relation between the derivative of the optimal value and the Lagrange multiplier. 

To compare $u_m$ with the algebraic profiles, we parametrize the latter by their mass. By Lemma~\ref{roots}, the function $\tau\mapsto\norm{w_\tau}_2^2$ is continuous and strictly decreasing on $[\tau_0,\infty)$ and tends to $0$ as $\tau\to\infty$. For $0<m\leq\norm{w_{\tau_0}}_2^2$ we denote by $\tau(m)$ its inverse, so that
\begin{equation}\label{tau-of-m}
 \norm{\wm}_2^2=m,\qquad q(\wm)\leq c_0m\leq Rm .
\end{equation}
The number $m_0$ in Theorem~\ref{main} is chosen in Section~\ref{sec:disk} so that $m_0\leq\norm{w_{\tau_0}}_2^2$; so $\tau(m)$ is defined for all $m\in(0,m_0]$, and $\wm\in\K_m$.

\begin{theorem}\label{comparison}
Under the assumptions of Theorem~\ref{main}, there is $C_0>0$ such that for every $m\in(0,m_0]$
\begin{equation}\label{general-comparison}
 0\leq\Sg(u_m)-\Sg(\wm)\leq C_0m,\qquad
 \frac{\norm{u_m-\wm}_2}{\sqrt m}\leq
              \left(\frac{2C_0}{\tau(m)}\right)^{1/2}.
\end{equation}
Suppose, in addition, that the normalized algebraic profiles converge, that is,
\begin{equation}\label{root-profile}
 \frac{\wm}{\sqrt m}\longrightarrow z_0
       \quad\text{strongly in }H^1(\R^N)\text{ as }m\to0^+
\end{equation}
for some $z_0\in H^1(\R^N)$. Then, as $m\to0^+$,
\begin{align}\label{profile-conclusion}
 &\frac{u_m}{\sqrt m}\longrightarrow z_0
       \quad\text{strongly in }H^1(\R^N),\\
 &\Sg(u_m)-\Sg(\wm)=o(m),\qquad
   \frac{\norm{u_m-\wm}_2}{\sqrt m}
                  =o\bigl(\tau(m)^{-1/2}\bigr),\notag\\
 &e(m)=\Sg(\wm)+\frac m2Q_a(z_0)+o(m),\notag
\end{align}
where $a=\partial_tf(\cdot,0)$ and
\begin{equation}\label{Qa}
 Q_a(v)\coloneqq\int_{\R^N}\bigl(|\nabla v|^2+(V-a)v^2\bigr)\dx .
\end{equation}
\end{theorem}

Since $\tau(m)\to\infty$, Theorem~\ref{comparison} says that $u_m$ and the algebraic profile of the same mass become close in $L^2$ after normalization. The energy splits into the large algebraic part $\Sg(\wm)$ and a correction of order $m$, which is the energy of the linearized problem evaluated at the limiting profile $z_0$. Condition \eqref{root-profile} can be verified for asymptotically homogeneous singularities (Theorem~\ref{sum-asymptotic}). For a single inverse power everything is explicit.

\begin{corollary}\label{power}
Assume \textup{(V)} and \eqref{F1}--\eqref{F2}. Let $\gamma>0$ and
\[
 g(x,t)=\A(x)t^{-\gamma-1},\qquad\text{where}\quad
 0\leq\A\in C^{0,\alpha}_{\mathrm{loc}}(\R^N),\quad
 \A\not\equiv0,\quad \phi\coloneqq\A^{1/(\gamma+2)}\in H^1(\R^N).
\]
Put $K=\norm{\phi}_2^2$ and $z_0=\phi/\sqrt K$. Then Theorems~\ref{main}--\ref{comparison} apply, with $c_0=q(z_0)$, and as $m\to0^+$
\begin{align}\label{power-asymptotic}
 \frac{u_m}{\sqrt m}&\longrightarrow z_0
           \quad\text{strongly in }H^1(\R^N),\qquad
 \norm{\frac{u_m}{\sqrt m}-z_0}_2=o\bigl(m^{(\gamma+2)/4}\bigr),\\
 e(m)&=\frac{K^{(\gamma+2)/2}}{\gamma}m^{-\gamma/2}
               +\frac12Q_a(z_0)m+o(m),\notag\\
 \lambda_m&=(K/m)^{(\gamma+2)/2}-Q_a(z_0)+o(1).\notag
\end{align}
\end{corollary}

There is no upper bound on $\gamma$ in Corollary~\ref{power}. The condition on $\A$, the admissible range of masses and the asymptotics depend on $\gamma$; in particular, we do not claim that $m_0$ can be chosen uniformly in $\gamma$. This should be compared with Dirichlet problems on bounded domains. There, the equation $-\Delta u=\A(x)u^{-\gamma-1}$ with a coefficient $\A$ which is positive and H\"older continuous up to the boundary has a solution in $H^1_0$ only if $\gamma+1<3$ \cite{LM}; see also \cite{SunZhang}. In $\R^N$ there is no boundary, and the decay of $\A$ expressed by $\A^{1/(\gamma+2)}\in H^1(\R^N)$ replaces this restriction.

\subsection*{Organization of the paper}
In Section~\ref{sec:singular} we collect the properties of the singular energy and of the algebraic profiles. In Section~\ref{sec:disk} we minimize $\J$ on $\K_m$. In Section~\ref{sec:euler} we derive the Euler--Lagrange equation, prove positivity and regularity of the minimizer, and complete the proof of Theorem~\ref{main}. Section~\ref{sec:mass} contains the proofs of Theorems~\ref{mass-curve} and~\ref{comparison}. In Section~\ref{sec:sums} we verify our assumptions for sums of singular terms, and in Section~\ref{sec:asymptotics} we compute the small-mass asymptotics for asymptotically homogeneous singularities and prove Corollary~\ref{power}. Section~\ref{sec:examples} contains examples.

\subsection*{Notation}
We write $\norm{\cdot}_r$ for the norm of $L^r(\R^N)$, $\ip{u}{v}=\int_{\R^N}uv\dx$ for the scalar product in $L^2(\R^N)$, and $\norm{u}_{H^1}^2=\norm{\nabla u}_2^2+\norm{u}_2^2$. By \eqref{q-coercive} and the Sobolev embedding, there are constants $C_p$ and $C_{2^*}$ such that $\norm{u}_p\leq C_p\,q(u)^{1/2}$ and $\norm{u}_{2^*}\leq C_{2^*}q(u)^{1/2}$ for all $u\in H^1(\R^N)$, where $p$ is the exponent from \eqref{F2}; moreover $\norm{u}_2^2\leq q(u)$. The constants $L$, $C_f$ and $p$ from \eqref{F2}, $\kappa$, $c_0$ and $R$ are fixed throughout; $C$ denotes a positive constant whose value may change from line to line.

\section{The singular energy and the algebraic profiles}\label{sec:singular}

In this section we use only the assumptions on $g$. We first translate the differential inequality \eqref{G2} into scaling properties of $g$ and $H$, and then we show that the algebraic profiles minimize the singular energy on mass balls.

\begin{lemma}\label{scaling}
Assume \eqref{G1}--\eqref{G2}. Then for every $x\in\R^N$, either $g(x,t)=0$ for all $t>0$, or $g(x,t)>0$ for all $t>0$. Moreover, for $b\geq1$ and $t>0$,
\begin{align}\label{g-scaling}
 b^{-1-\gamma_+}g(x,t)
 &\leq g(x,bt)\leq b^{-1-\gamma_-}g(x,t),\\
 b^{-\gamma_+}H(x,t)
 &\leq H(x,bt)\leq b^{-\gamma_-}H(x,t),\label{H-scaling}
\end{align}
and for every $t>0$
\begin{equation}\label{HD}
 \gamma_-H(x,t)\leq t g(x,t)\leq\gamma_+H(x,t).
\end{equation}
Consequently, if $\Sg(u)<\infty$, then $\Dg(u)<\infty$, $\Sg(bu)<\infty$ for every $b>0$, and
\begin{equation}\label{amplitude-S}
 \frac{\dd}{\dd b}\Sg(b u)=-\frac1b\Dg(b u).
\end{equation}
\end{lemma}
\begin{proof}
By \eqref{G2}, $|\partial_tg(x,t)|\leq(1+\gamma_+)g(x,t)/t$. If $g(x,t_0)=0$ for some $t_0>0$, then Gronwall's inequality on compact subintervals of $(0,\infty)$ gives $g(x,\cdot)\equiv0$. If $g(x,\cdot)>0$, then \eqref{G2} says that $-(1+\gamma_+)/t\leq\partial_t\log g(x,t)\leq-(1+\gamma_-)/t$; integrating over $[t,bt]$ we obtain \eqref{g-scaling}. Since
\[
 \int_1^\infty g(x,bt)\dd b=\frac{H(x,t)}t,\qquad \int_1^\infty b^{-1-\gamma}\dd b=\frac1\gamma,
\]
integrating \eqref{g-scaling} with respect to $b\in[1,\infty)$ gives
\[
 \frac{tg(x,t)}{\gamma_+}\leq H(x,t)\leq\frac{tg(x,t)}{\gamma_-},
\]
which is \eqref{HD}; in particular, $H(x,t)<\infty$ for $t>0$. Writing $H(x,bt)=\int_{bt}^\infty g(x,s)\ds=b\int_t^\infty g(x,bs)\ds$ and using \eqref{g-scaling}, we obtain \eqref{H-scaling}. These inequalities, together with their reversed versions for $0<b<1$, imply the assertions about $\Sg(bu)$ and $\Dg(u)$. Finally, on every compact interval of positive values of $b$, the integrand $\bigl|\partial_bH(x,bu)\bigr|=g(x,bu)u$ is bounded by a fixed multiple of $H(x,u)$, by \eqref{g-scaling} and \eqref{HD}. Hence we may differentiate under the integral sign, which proves \eqref{amplitude-S}.
\end{proof}

Recall that the algebraic profiles $w_\tau$ were defined in \eqref{algebraic-root}. The next lemma shows that the algebraic profile of mass $m$ is the unique minimizer of $\Sg$ on the nonnegative part of the mass ball.

\begin{lemma}\label{roots}
Assume \eqref{G1}--\eqref{G3}. For $\tau\geq\tau_0$,
\begin{equation}\label{root-bounds}
 \left(\frac{\tau}{\tau_0}\right)^{-1/(\gamma_-+2)}w_{\tau_0}
 \leq w_\tau\leq
 \left(\frac{\tau}{\tau_0}\right)^{-1/(\gamma_++2)}w_{\tau_0}.
\end{equation}
The function $\tau\mapsto\norm{w_\tau}_2^2$ is continuous and strictly decreasing on $[\tau_0,\infty)$, and it tends to zero as $\tau\to\infty$. Moreover,
\begin{equation}\label{root-energy}
 \Dg(w_\tau)=\tau\norm{w_\tau}_2^2,\qquad
 \frac{\tau}{\gamma_+}\norm{w_\tau}_2^2
 \leq\Sg(w_\tau)\leq
 \frac{\tau}{\gamma_-}\norm{w_\tau}_2^2 .
\end{equation}
Finally, for every $m\in(0,\norm{w_{\tau_0}}_2^2]$ and every nonnegative $v\in L^2(\R^N)$,
\begin{equation}\label{sharp}
 \Sg(v)-\Sg(\wm)\geq
 \frac{\tau(m)}2
 \Bigl(m-\norm{v}_2^2+\norm{v-\wm}_2^2\Bigr).
\end{equation}
In particular, $\wm$ is the unique minimizer of $\Sg$ on $\{v\in L^2(\R^N):\ v\geq0,\ \norm{v}_2^2\leq m\}$.
\end{lemma}
\begin{proof}
Fix $x\in\Omega$. Differentiating $g(x,w_\tau)=\tau w_\tau$ with respect to $\tau$ we get
\[
 \partial_\tau w_\tau=-\frac{w_\tau}{\tau-\partial_tg(x,w_\tau)} .
\]
By \eqref{G2} and \eqref{algebraic-root}, $-\partial_tg(x,w_\tau)\in[(1+\gamma_-)\tau,(1+\gamma_+)\tau]$, and therefore
\[
 \frac1{(\gamma_++2)\tau}
 \leq-\partial_\tau\log w_\tau
 \leq\frac1{(\gamma_-+2)\tau}.
\]
Integration over $[\tau_0,\tau]$ gives \eqref{root-bounds}. The map $\tau\mapsto w_\tau(x)$ is continuous and, for $\tau\geq\tau_0$, dominated by $w_{\tau_0}\in L^2(\R^N)$; hence $\tau\mapsto\norm{w_\tau}_2^2$ is continuous. It is strictly decreasing because $w_\tau(x)$ is strictly decreasing in $\tau$ on the nonempty open set $\Omega$, and it tends to zero by \eqref{root-bounds}. Identity \eqref{algebraic-root} gives $\Dg(w_\tau)=\tau\norm{w_\tau}_2^2$, and \eqref{HD} gives the bounds for $\Sg(w_\tau)$.

To prove \eqref{sharp}, write $w=\wm$ and $\tau=\tau(m)$. Since $H(x,\cdot)$ is convex and $\partial_tH(x,w)=-g(x,w)=-\tau w$ on $\Omega$, we have
\[
 H(x,v)-H(x,w)\geq-\tau w\,(v-w)\qquad\text{for }x\in\Omega,
\]
and both sides vanish outside $\Omega$. Integrating and using the identity
\[
 -2\ip{w}{v-w}=m-\norm{v}_2^2+\norm{v-w}_2^2,
\]
we obtain \eqref{sharp}. If $\norm{v}_2^2\leq m$, the right-hand side of \eqref{sharp} is nonnegative and vanishes only for $v=w$.
\end{proof}

Combining \eqref{HD} with \eqref{sharp} and \eqref{root-energy}, we obtain a lower bound for $\Dg$ on the mass ball, which will force minimizers onto the mass sphere:
\begin{equation}\label{D-lower}
 \Dg(v)\geq\gamma_-\Sg(v)\geq\gamma_-\Sg(\wm)\geq
       \frac{\gamma_-}{\gamma_+}\tau(m)m
 \qquad\text{if }v \in \cD_m,\ v\geq0,\ \Sg(v)<\infty.
\end{equation}
Since $\tau(m)\to\infty$ as $m\to0^+$, the singular term dominates the quadratic energy, which is of order $m$ on $\K_m$.

\section{Minimization on the mass ball}\label{sec:disk}

\subsection*{Estimates for the regular part}
For $\rho>0$ let
\[
 \omega(\rho)\coloneqq C_f\Bigl(C_p^p\,\rho^{(p-2)/2}+C_{2^*}^{2^*}\,\rho^{(2^*-2)/2}\Bigr),
\]
where $C_f$ and $p$ are given by \eqref{F2} and $C_p$, $C_{2^*}$ are the embedding constants fixed in the last paragraph of the introduction. The function $\omega$ is nondecreasing and, since $p>2$, $\omega(\rho)\to0$ as $\rho\to0^+$. 
Integrating \eqref{F2} and using the Sobolev and H\"older inequalities, we obtain for $t\geq0$ and $u\in H^1(\R^N)$, $u\geq0$,
\begin{align}\label{f-bounds}
 |f(x,t)|&\leq Lt+C_f\bigl(t^{p-1}+t^{2^*-1}\bigr),\qquad
 |F(x,t)|\leq\frac L2t^2+C_f\bigl(t^p+t^{2^*}\bigr),\\
 |\F(u)|&\leq\frac L2\norm{u}_2^2+\omega\bigl(q(u)\bigr)q(u),\qquad
 \left|\int_{\R^N}f(x,u)u\dx\right|
     \leq L\norm{u}_2^2+\omega\bigl(q(u)\bigr)q(u).\notag
\end{align}
Extending $F$ evenly, $F(x,t)=F(x,|t|)$, we see that $\F$ is of class $C^1$ on $H^1(\R^N)$.

\subsection*{Strong convexity}
For $\rho>0$, recall \eqref{Crho}, and let $\iota_{\mathcal C_\rho}$ be the indicator function of $\mathcal C_\rho$, equal to $0$ on $\mathcal C_\rho$ and to $+\infty$ elsewhere. We also write
\[
 G(u)\coloneqq\frac12q(u)-\F(u),\qquad\text{so that}\qquad \J=G+\Sg .
\]

\begin{lemma}\label{convexity}
If $\omega(\rho)\leq1/4$, then for all $u,v\in\mathcal C_\rho$ and $\theta\in[0,1]$
\begin{equation}\label{strong-convex}
 \J((1-\theta)u+\theta v)
 \leq(1-\theta)\J(u)+\theta\J(v)
       -\frac14\theta(1-\theta)q(u-v),
\end{equation}
and
\begin{align}
 G(v)&\geq G(u)+G'(u)(v-u)+\tfrac14q(v-u),\label{G-supporting}\\
 G'(v)(v-u)-G'(u)(v-u)&\geq\tfrac12q(v-u).\label{G-monotone}
\end{align}
Moreover, the functional $\J+\iota_{\mathcal C_\rho}$ is weakly lower semicontinuous on $H^1(\R^N)$ whenever it is not identically $+\infty$.
\end{lemma}
\begin{proof}
Fix $u,v\in\mathcal C_\rho$ and put $h=v-u$, $z_\theta=u+\theta h$ and $\varphi(\theta)=G(z_\theta)$ for $\theta\in[0,1]$. Since $0\leq z_\theta\leq u+v$, condition \eqref{F2} gives
\[
 |\partial_tf(x,z_\theta)|h^2
 \leq\bigl(L+C_f((u+v)^{p-2}+(u+v)^{2^*-2})\bigr)h^2\in L^1(\R^N).
\]
By dominated convergence, $\varphi\in C^2([0,1])$. Using \eqref{q-coercive}, the H\"older inequality and $z_\theta\in\mathcal C_\rho$, we get
\begin{align*}
 \varphi''(\theta)
 &=q(h)-\int_{\R^N}\partial_tf(x,z_\theta)h^2\dx\\
 &\geq q(h)-L\norm{h}_2^2
       -C_f\norm{z_\theta}_p^{p-2}\norm{h}_p^2
       -C_f\norm{z_\theta}_{2^*}^{2^*-2}\norm{h}_{2^*}^2\\
 &\geq\left(1-\frac L{1+4L}-\omega\bigl(q(z_\theta)\bigr)\right)q(h)
 \geq\frac12q(h).
\end{align*}
Since $\theta\mapsto\varphi(\theta)-\frac14q(h)\theta^2$ is convex, we obtain \eqref{strong-convex} for $G$, as well as $\varphi(1)\geq\varphi(0)+\varphi'(0)+\frac14q(h)$ and $\varphi'(1)-\varphi'(0)\geq\frac12q(h)$, that is, \eqref{G-supporting} and \eqref{G-monotone}. Since $\Sg$ is convex, \eqref{strong-convex} holds also for $\J$.

The functional $\Sg$ is lower semicontinuous with respect to the norm by Fatou's lemma, $G$ is continuous, and $\mathcal C_\rho$ is closed and convex. Hence $\J+\iota_{\mathcal C_\rho}$ is convex and norm lower semicontinuous, and its epigraph is weakly closed; see \cite[Chapter~3]{Brezis}.
\end{proof}

\subsection*{Choice of $m_0$}
We now fix $m_0\in(0,\norm{w_{\tau_0}}_2^2]$ so small that
\begin{align}
 \omega(Rm_0)&\leq\frac14,\label{threshold1}\\
 R\,\omega(Rm_0)+c_0\,\omega(c_0m_0)&<
        \frac{R-c_0-2L}{2},\label{threshold2}\\
 \frac{\gamma_-}{\gamma_+}\tau(m_0)
       &>R+L+R\,\omega(Rm_0).\label{threshold3}
\end{align}
This is possible because $\omega(\rho)\to0$ as $\rho\to0^+$, $R>c_0+2L$, and $\tau(m)\to\infty$ as $m\to0^+$. Since $\omega$ is nondecreasing and $\tau$ is decreasing, all three conditions remain true when $m_0$ is replaced by any $m\in(0,m_0]$. Their meaning is as follows: \eqref{threshold1} makes $\J$ strongly convex on $\K_m$ (Lemma~\ref{convexity}); \eqref{threshold2} guarantees that functions on the part of the boundary with $q(u)=Rm$ have larger energy than the algebraic profile $\wm$; and \eqref{threshold3} says that the singular term dominates the remaining terms, which pushes minimizers onto the mass sphere.

\begin{proposition}\label{disk}
For every $m\in(0,m_0]$, $\J$ has a unique minimizer $u_m$ on $\K_m$, every minimizing sequence converges to $u_m$ strongly in $H^1(\R^N)$, and
\begin{equation}\label{active}
 q(u_m)<Rm,\qquad \norm{u_m}_2^2=m,\qquad
 \int_{\R^N}f(x,u_m)u_m\dx+\Dg(u_m)-q(u_m)>0.
\end{equation}
\end{proposition}
\begin{proof}
\emph{Existence and uniqueness.} By \eqref{tau-of-m} and \eqref{root-energy}, $\wm\in\K_m$ and $\J(\wm)<\infty$. The set $\K_m=\mathcal C_{Rm}\cap\cD_m$ is convex, closed and bounded, hence weakly compact. The indicator function of the mass ball is convex and lower semicontinuous, so by Lemma~\ref{convexity} and \eqref{threshold1} the functional $\J+\iota_{\K_m}$ is weakly lower semicontinuous. The direct method gives a minimizer, which is unique by \eqref{strong-convex}.

\emph{Minimizing sequences.} If $(v_n)\subset\K_m$ is a minimizing sequence, then \eqref{strong-convex} with $\theta=1/2$ and the minimality of $u_m$ give
\[
 \J(u_m)\leq\J\Bigl(\frac{v_n+u_m}2\Bigr)\leq\frac12\J(v_n)+\frac12\J(u_m)-\frac1{16}q(v_n-u_m),
\]
that is, $\frac1{16}q(v_n-u_m)\leq\frac12\bigl(\J(v_n)-\J(u_m)\bigr)\to0$.

\emph{The quadratic constraint is not active.} Let $v\in\K_m$ with $q(v)=Rm$. By \eqref{sharp}, $\Sg(v)\geq\Sg(\wm)$, and by \eqref{f-bounds}, $\F(v)\leq\frac L2m+R\,\omega(Rm)m$. Hence
\[
 \J(v)\geq\Sg(\wm)+\frac{R-L}{2}m-R\,\omega(Rm)m.
\]
On the other hand, by \eqref{tau-of-m} and \eqref{f-bounds},
\[
 \J(\wm)\leq\Sg(\wm)+\frac{c_0+L}{2}m+c_0\,\omega(c_0m)m.
\]
By \eqref{threshold2}, $\J(v)>\J(\wm)$, so $v$ is not a minimizer and $q(u_m)<Rm$.

\emph{The mass constraint is active.} Since $\Sg(0)=+\infty$, we have $u_m\neq0$. Suppose that $\norm{u_m}_2^2<m$. Then $(1+t)u_m\in\K_m$ for all sufficiently small $t>0$, because both constraints are strict. By Lemma~\ref{scaling}, \eqref{f-bounds} and \eqref{D-lower},
\begin{align*}
 \left.\frac{\dd}{\dd t}\J\bigl((1+t)u_m\bigr)\right|_{t=0}
 &=q(u_m)-\int_{\R^N}f(x,u_m)u_m\dx-\Dg(u_m)\\
 &\leq \bigl(R+L+R\,\omega(Rm)\bigr)m
                -\frac{\gamma_-}{\gamma_+}\tau(m)m<0,
\end{align*}
where the last inequality follows from \eqref{threshold3}. This contradicts the minimality of $u_m$. Thus $\norm{u_m}_2^2=m$, and the same estimate gives the last inequality in \eqref{active}.
\end{proof}

\begin{remark}\label{rem:ball-to-sphere}
The idea of minimizing on the mass ball and then showing that the minimizer lies on the mass sphere comes from \cite{BM}. There, the energy is minimized on the ball intersected with a Nehari--Poho\v{z}aev constraint, and minimizers in the interior of the ball are excluded by a Lagrange multiplier argument combined with the Poho\v{z}aev identity; see \cite[Lemma~2.8]{BM}. 
\end{remark}

\section{The Euler--Lagrange equation and positivity}\label{sec:euler}

Since $\Sg$ may be infinite, we cannot differentiate $\J$ at $u_m$ in arbitrary directions. We first use variations $u_m+th$ with $h\geq0$, which do not decrease $u_m$ and therefore keep $\Sg$ finite. This gives an inequality which shows that $g(x,u_m)$ is integrable against $H^1$ functions. Then we prove that $u_m$ is bounded away from zero on compact sets, which makes two-sided variations with compact support admissible.

\begin{lemma}\label{one-sided}
Let $m\in(0,m_0]$, $u=u_m$ and $\mu=\mu_m$, where $\mu_m$ is given by \eqref{multiplier}. Then
\begin{equation}\label{supersolution}
 \int_{\R^N}g(x,u)h\dx
 \leq q(u,h)+\mu\ip{u}{h}-\int_{\R^N}f(x,u)h\dx
 \qquad\text{for all }h\in H^1(\R^N),\ h\geq0.
\end{equation}
In particular, the integral $\int_{\R^N}g(x,u)h\dx$ converges absolutely and depends continuously on $h\in H^1(\R^N)$.
\end{lemma}
\begin{proof}
Since $\Sg(u)<\infty$, we have $u>0$ a.e. on $\Omega$. Fix $h\in H^1(\R^N)$, $h\geq0$, and for $t\geq0$ set
\[
 z_t=u+th,\qquad \varrho_t=\frac{\sqrt m}{\norm{z_t}_2},
 \qquad v_t=\varrho_tz_t .
\]
Then $\norm{v_t}_2^2=m$, and $v_t\in\K_m$ for small $t$, because $q(u)<Rm$. Moreover, since $u,h\geq0$,
\[
 \varrho_t\leq1,\qquad \varrho_0=1,\qquad
 \varrho'_0=-\frac{\ip{u}{h}}m,\qquad \Sg(z_t)\leq\Sg(u).
\]
We split $\J(v_t)-\J(u)$ into three parts.

\emph{The singular energy without normalization.} By convexity of $H(x,\cdot)$, the nonnegative quotients $\bigl(H(x,u)-H(x,u+th)\bigr)/t$ increase to $g(x,u)h$ as $t\to0^+$. The monotone convergence theorem gives
\begin{equation}\label{one-sided-H}
 \lim_{t\to0^+}\frac{\Sg(z_t)-\Sg(u)}t
       =-\int_{\R^N}g(x,u)h\dx\in[-\infty,0].
\end{equation}

\emph{The effect of the normalization.} By \eqref{amplitude-S},
\begin{equation}\label{normalization-H}
 \Sg(\varrho_tz_t)-\Sg(z_t)
       =\int_{\varrho_t}^1\frac{\Dg(bz_t)}b\dd b.
\end{equation}
For $b\in[\frac12,1]$, \eqref{HD}, the monotonicity of $H(x,\cdot)$ and \eqref{H-scaling} give
\[
 0\leq g(x,bz_t)bz_t
 \leq\gamma_+H(x,bz_t)
 \leq\gamma_+H(x,bu)
 \leq\gamma_+2^{\gamma_+}H(x,u).
\]
Since $g(x,bz_t)bz_t\to g(x,u)u$ a.e. as $(t,b)\to(0,1)$, dominated convergence in \eqref{normalization-H} yields
\begin{equation}\label{normalization-limit}
 \lim_{t\to0^+}
 \frac{\Sg(\varrho_tz_t)-\Sg(z_t)}t
       =\frac{\ip{u}{h}}m\Dg(u).
\end{equation}

\emph{The smooth part.} Since $\frac{\dd}{\dd t}v_t\big|_{t=0}=h-\frac{\ip{u}{h}}mu$,
\[
 \left.\frac{\dd}{\dd t}G(v_t)\right|_{t=0}
 =q(u,h)-\int_{\R^N}f(x,u)h\dx
 -\frac{\ip{u}{h}}m
       \left(q(u)-\int_{\R^N}f(x,u)u\dx\right).
\]
By minimality, $\liminf_{t\to0^+}\bigl(\J(v_t)-\J(u)\bigr)/t\geq0$. Adding the three limits we see that the integral in \eqref{one-sided-H} is finite, and rearranging the terms we obtain \eqref{supersolution}.

Finally, for $\eta\in H^1(\R^N)$ we apply \eqref{supersolution} with $h=|\eta|$. The right-hand side is bounded by $C(u,\mu)\norm{\eta}_{H^1}$, by the Sobolev embedding and \eqref{f-bounds}. This proves absolute convergence and continuity.
\end{proof}

One-sided variations of this kind are classical for singular Dirichlet problems with a fixed frequency; see, e.g., \cite{SWL,CD}. The new ingredient here is the control \eqref{normalization-H}--\eqref{normalization-limit} of the mass normalization.

\begin{lemma}\label{positivity}
Let $m\in(0,m_0]$. For every compact set $D\subset\R^N$ there is $c_D>0$ such that $u_m\geq c_D$ a.e. on $D$.
\end{lemma}
\begin{proof}
Write $u=u_m$ and $\lambda=\kappa+\mu_m$. Since $q(u,h)+\mu_m\ip{u}{h}=\int(\nabla u\cdot\nabla h+(V+\lambda)uh)\dx$, inequality \eqref{supersolution}, $g\geq0$ and \eqref{f-bounds} give
\begin{equation}\label{rough-super}
 \int_{\R^N}\nabla u\cdot\nabla h\dx
 \geq-\int_{\R^N}
 \bigl((V+\lambda)u+Lu+C_f(u^{p-1}+u^{2^*-1})\bigr)h\dx
 \qquad\text{for }h\in H^1(\R^N),\ h\geq0.
\end{equation}
For $0<\delta<1$ let $\chi_\delta$ be a continuous function equal to $1$ on $[0,1]$, linear on $[1,1+\delta]$ and equal to $0$ on $[1+\delta,\infty)$, and put
\[
 T_\delta(t)=\int_0^t\chi_\delta(s)\ds,\qquad
 \Lambda=\norm{(V+\lambda)_+}_\infty+L+C_f\bigl(2^{p-2}+2^{2^*-2}\bigr).
\]
For $0\leq\psi\in C_c^\infty(\R^N)$ we test \eqref{rough-super} with $h=\psi\chi_\delta(u)$. Since $\chi_\delta'\leq0$, $u\leq2$ where $\chi_\delta(u)\neq0$, and $t\chi_\delta(t)\leq T_\delta(t)$, we get
\[
 \int_{\R^N}\nabla T_\delta(u)\cdot\nabla\psi\dx
 \geq-\Lambda\int_{\R^N}u\chi_\delta(u)\psi\dx
 \geq-\Lambda\int_{\R^N}T_\delta(u)\psi\dx.
\]
Letting $\delta\to0^+$, we see that $-\Delta\min\{u,1\}+\Lambda\min\{u,1\}\geq0$ weakly in $\R^N$. The function $\min\{u,1\}$ is nonnegative and not identically zero. The weak Harnack inequality \cite[Theorem~8.18]{GT}, applied on a chain of overlapping balls, cf. \cite[Proof of Proposition 3.1]{BDS}, shows that its essential infimum on every compact set is positive.
\end{proof}

\begin{proposition}\label{Euler}
Let $m\in(0,m_0]$. Then $u_m$ satisfies \eqref{weak} with $\lambda=\lambda_m$ given by \eqref{multiplier}. Moreover, $u_m\in C^{2,\alpha}_{\mathrm{loc}}(\R^N)$ and $u_m(x)>0$ for every $x\in\R^N$.
\end{proposition}
\begin{proof}
Let $u=u_m$ and $\eta\in C_c^\infty(\R^N)$. By Lemma~\ref{positivity}, $u+t\eta$ has a common positive lower bound on $\supp\eta$ for $|t|$ small, so the functions
\[
 v_t=\frac{\sqrt m}{\norm{u+t\eta}_2}(u+t\eta)
\]
belong to $\K_m$ for small $t$ of both signs. Since $g$ is locally bounded and decreasing in its second variable, $\Sg(u+t\eta)$ can be differentiated under the integral sign; outside $\supp\eta$ the integrand does not change. For the normalization term we use the majorant from the proof of Lemma~\ref{one-sided} outside $\supp\eta$ and a constant majorant on $\supp\eta$. Hence $t\mapsto\J(v_t)$ is differentiable at $t=0$, and since $t=0$ is a minimum point,
\[
 q(u,\eta)+\mu_m\ip{u}{\eta}
 =\int_{\R^N}f(x,u)\eta\dx+\int_{\R^N}g(x,u)\eta\dx.
\]
All terms are continuous with respect to $\eta\in H^1(\R^N)$, by \eqref{f-bounds} and Lemma~\ref{one-sided}, so by density this identity holds for all $\eta\in H^1(\R^N)$. This is \eqref{weak} with $\lambda=\kappa+\mu_m=\lambda_m$.

For the regularity, fix a ball $B$. By Lemma~\ref{positivity} there is $c_B>0$ such that $u\geq c_B$ in $B$. Since $g(x,\cdot)$ is decreasing,
\[
 0\leq\frac{g(x,u)}{u}\leq\frac{g(x,c_B)}{c_B}\qquad\text{for }x\in B,
\]
and the right-hand side is bounded on $\overline B$ because $g(\cdot,c_B)$ is continuous by \eqref{G1}. Moreover, \eqref{F2} gives $|f(x,u)|/u\leq L+C_f\bigl(u^{p-2}+u^{2^*-2}\bigr)\in L^{N/2}(B)$, since $u\in L^{2^*}(\R^N)$ and $(2^*-2)\frac N2=2^*$. Hence $u$ solves
\[
 -\Delta u=W(x)u,\qquad
 W(x)=\frac{f(x,u)+g(x,u)}u-(V+\lambda_m)
             \in L^{N/2}_{\mathrm{loc}}(\R^N).
\]
Now the regularity $u \in C^{2,\alpha}_{\mathrm{loc}}(\R^N)$ follows from Brezis--Kato iteration procedure \cite{BrezisKato} and Schauder estimates, see \cite[Appendix B]{Struwe}.
\end{proof}

\begin{proof}[Proof of Theorem~\ref{main}]
Statements (i) and (ii) follow from Propositions~\ref{disk} and~\ref{Euler}. It remains to prove uniqueness among solutions and \eqref{growth}. Let $(\lambda,u)$ be a positive finite-energy weak solution of \eqref{problem} with $q(u)\leq Rm$; in particular $u\in\K_m$. Testing \eqref{weak} with $h=u$ we get
\[
 \mu\coloneqq\lambda-\kappa
  =\frac1m\left(\int_{\R^N}f(x,u)u\dx+\Dg(u)-q(u)\right)>0,
\]
where positivity follows from \eqref{f-bounds}, \eqref{D-lower} and \eqref{threshold3}, as in the proof of Proposition~\ref{disk}. Let $v\in\K_m$ with $\Sg(v)<\infty$. By \eqref{G-supporting} and the convexity of $H(x,\cdot)$,
\begin{align*}
 \J(v)-\J(u)
 &\geq q(u,v-u)-\int_{\R^N}f(x,u)(v-u)\dx
       -\int_{\R^N}g(x,u)(v-u)\dx+\frac14q(v-u)\\
 &=-\mu\ip{u}{v-u}+\frac14q(v-u)\\
 &=\frac14q(v-u)+\frac\mu2\norm{v-u}_2^2
                  +\frac\mu2\bigl(m-\norm{v}_2^2\bigr),
\end{align*}
where we used \eqref{weak} with $h=v-u$ and the identity $-2\ip{u}{v-u}=m-\norm{v}_2^2+\norm{v-u}_2^2$. Consequently, $u$ minimizes $\J$ on $\K_m$, so $u=u_m$ and $\lambda=\lambda_m$ by \eqref{multiplier}. The same computation with $u=u_m$ proves \eqref{growth}. Finally, since $q(u_m)<Rm$, a small neighbourhood of $u_m$ in the nonnegative part of the mass sphere is contained in $\K_m$, and there $\E$ and $\J$ differ by the constant $\kappa m/2$. By \eqref{growth}, $u_m$ is a strict local minimizer of $\E$ on the nonnegative part of the mass sphere.
\end{proof}

\begin{remark}[Independence of $R$]\label{R-independence}
Let $R<R'$ be two admissible numbers, that is, $R,R'>c_0+2L$, and let $m_0(R)$, $m_0(R')$ be the corresponding thresholds. For $m\in(0,\min\{m_0(R),m_0(R')\}]$ the minimizer $u_m^{(R)}$ is a positive finite-energy weak solution with $q(u_m^{(R)})<Rm<R'm$, so by Theorem~\ref{main}(iii) for $R'$ it coincides with $u_m^{(R')}$. Hence, for small $m$, the solution $u_m$ and the frequency $\lambda_m$ do not depend on the choice of $R$. Consequently, every family $(u^{(m)})$ of positive finite-energy weak solutions of mass $m$ with $\limsup_{m\to0^+}q(u^{(m)})/m<\infty$ coincides with $u_m$ for all sufficiently small $m$.
\end{remark}

\begin{remark}[Nonnegative solutions]\label{nonnegative}
The uniqueness statement in Theorem~\ref{main}(iii) holds in the larger class of nonnegative finite-energy weak solutions, defined as in Definition~\ref{def-solution} with ``$u>0$ a.e.'' replaced by ``$u\geq0$''. Indeed, the proof above uses only $u\geq0$, $\norm{u}_2^2=m$, $q(u)\leq Rm$, $\Sg(u)<\infty$ and the weak equation. Finiteness of $\Sg(u)$ gives $u>0$ a.e. on $\Omega$, which is all that the convexity argument for $\Sg$ requires. Positivity on all of $\R^N$ then follows from $u=u_m$.
\end{remark}

\section{Dependence on the mass and comparison with the algebraic profiles}\label{sec:mass}

\begin{proof}[Proof of Theorem~\ref{mass-curve}]
\emph{Continuity of $m\mapsto u_m$.} Let $m_n\to m\in(0,m_0]$ and write $u_n=u_{m_n}$. Since $q(u_n)\leq Rm_n$, a subsequence converges weakly in $H^1(\R^N)$ to some $u\in\K_m$. The functions
\[
 v_n=\sqrt{\frac{m_n}{m}}\,u_m
\]
belong to $\K_{m_n}$, and $\J(v_n)\to\J(u_m)$ by Lemma~\ref{scaling} and the continuity of $G$. All $u_n$ lie in $\mathcal C_{Rm_0}$, where $\J$ is weakly lower semicontinuous by Lemma~\ref{convexity}. Therefore
\[
 \J(u)\leq\liminf_{n\to\infty}\J(u_n)
       \leq\limsup_{n\to\infty}\J(u_n)
       \leq\lim_{n\to\infty}\J(v_n)=\J(u_m).
\]
By uniqueness of the minimizer, $u=u_m$ and $\J(u_n)\to\J(u_m)$. Applying \eqref{strong-convex} to $u_n,v_n\in\K_{m_n}$ with $\theta=\frac12$ and using the minimality of $u_n$ we get
\[
 \frac1{16}q(u_n-v_n)
 \leq\frac12\bigl(\J(v_n)-\J(u_n)\bigr)\longrightarrow0.
\]
Since $v_n\to u_m$, we conclude that $u_n\to u_m$ strongly in $H^1(\R^N)$; the limit does not depend on the subsequence, so the whole sequence converges.

\emph{Continuity of $m\mapsto\lambda_m$.} From $\J(u_n)\to\J(u_m)$ and the continuity of $G$ we get $\Sg(u_n)\to\Sg(u_m)$. Passing to a subsequence, $u_n\to u_m>0$ a.e., hence $H(x,u_n)\to H(x,u_m)$ a.e.; since these functions are nonnegative and their integrals converge, $H(x,u_n)\to H(x,u_m)$ in $L^1(\R^N)$. As $0\leq g(x,u_n)u_n\leq\gamma_+H(x,u_n)$ by \eqref{HD}, the family $\{ g(x,u_n) u_n \}_n$ is uniformly integrable and tight, and Vitali convergence theorem gives $\Dg(u_n)\to\Dg(u_m)$. The remaining terms in \eqref{multiplier} are continuous with respect to strong convergence in $H^1(\R^N)$. Hence $\lambda_{m_n}\to\lambda_m$.

\emph{Strict monotonicity of $m\mapsto\lambda_m$.} Let $0<m_1<m_2\leq m_0$, $u_i=u_{m_i}$, and $\xi=u_2-u_1$. Since $G'(u)h=q(u,h)-\int f(x,u)h\dx$, subtracting the equations \eqref{weak} for $u_2$ and $u_1$ and testing with $\xi$ we obtain
\[
 G'(u_2)\xi-G'(u_1)\xi
 =-\mu_{m_2}\ip{u_2}{\xi}+\mu_{m_1}\ip{u_1}{\xi}
 +\int_{\R^N}\bigl(g(x,u_2)-g(x,u_1)\bigr)\xi\dx .
\]
The last integral is nonpositive because $g(x,\cdot)$ is decreasing. Since $u_1,u_2\in\mathcal C_{Rm_0}$, inequality \eqref{G-monotone} gives
\[
 \frac12q(\xi)
 \leq-\mu_{m_2}\ip{u_2}{\xi}+\mu_{m_1}\ip{u_1}{\xi}.
\]
Using $2\ip{u_2}{\xi}=m_2-m_1+\norm{\xi}_2^2$ and $2\ip{u_1}{\xi}=m_2-m_1-\norm{\xi}_2^2$, we obtain
\begin{equation}\label{frequency-monotonicity}
 (\lambda_{m_1}-\lambda_{m_2})(m_2-m_1)
 \geq q(\xi)+(\mu_{m_1}+\mu_{m_2})\norm{\xi}_2^2>0.
\end{equation}

\emph{The derivative of $e$.} We compare the energies at nearby masses by rescaling the minimizers in both directions, as in \cite[Theorem~2.5]{DOVETTA2020107352}. For $u\in H^1(\R^N)$ with $\Sg(u)<\infty$ and $b>0$,
\begin{equation}\label{amplitude-E}
 \frac{\dd}{\dd b}\E(bu)
 =bQ(u)-\int_{\R^N}f(x,bu)u\dx-\frac1b\Dg(bu).
\end{equation}
For $u=u_m$ and $b=1$, this equals $-\lambda_m m$ by \eqref{weak} with $h=u_m$. The second derivative of $b\mapsto\E(bu_n)$ is bounded for $b\in[\frac12,2]$, uniformly with respect to $n$, whenever $m_n\to m$. Indeed, for the singular part
\[
 0\leq-\int_{\R^N}\partial_tg(x,bu_n)u_n^2\dx
 \leq\frac{1+\gamma_+}{b^2}\Dg(bu_n)
 \leq\frac{1+\gamma_+}{b^2}\gamma_+2^{\gamma_+}\Sg(u_n)
\]
by \eqref{G2}, \eqref{HD} and \eqref{H-scaling}, and $\sup_n\Sg(u_n)<\infty$ because $\Sg(u_n)\to\Sg(u_m)$. For the regular part, \eqref{F2} gives
\[
 \int_{\R^N}|\partial_tf(x,bu_n)|u_n^2\dx\leq Lm_n+C_f\bigl(2^{p-2}\norm{u_n}_p^p+2^{2^*-2}\norm{u_n}_{2^*}^{2^*}\bigr),
\]
which is bounded because $q(u_n)\leq Rm_0$.

Let $m'$ be close to $m$. Then $\sqrt{m'/m}\,u_m\in\K_{m'}$ and $\sqrt{m/m'}\,u_{m'}\in\K_m$; indeed, $q(u_m)<Rm$, and $q(u_{m'})/m'\to q(u_m)/m$ by the continuity proved above. Since $u_{m'}$ minimizes $\E$ among functions in $\K_{m'}$ of mass $m'$, and similarly for $u_m$, the identity $\frac{\dd}{\dd b}\E(bu_m)|_{b=1}=-\lambda_mm$ and the bound on the second derivatives give
\begin{align*}
 e(m')-e(m)&\leq-\frac{\lambda_m}{2}(m'-m)+O\bigl((m'-m)^2\bigr),\\
 e(m')-e(m)&\geq-\frac{\lambda_{m'}}{2}(m'-m)+O\bigl((m'-m)^2\bigr).
\end{align*}
By the continuity of $m\mapsto\lambda_m$, this proves \eqref{e-derivative}, including the one-sided version at $m_0$. Since $\lambda_m>\kappa>0$ and $\lambda_m$ is strictly decreasing, $e$ is strictly decreasing and strictly convex.
\end{proof}

\begin{proof}[Proof of Theorem~\ref{comparison}]
Since $\wm\in\K_m$, minimality of $u_m$ and \eqref{sharp} give
\begin{equation}\label{energy-comparison}
 0\leq\Sg(u_m)-\Sg(\wm)
 \leq\frac12\bigl(q(\wm)-q(u_m)\bigr)+\F(u_m)-\F(\wm).
\end{equation}
The upper bound in \eqref{general-comparison} follows from \eqref{f-bounds}, $q(u_m)\leq Rm$ and $q(\wm)\leq c_0m$. Since both functions have mass $m$, \eqref{sharp} also gives
\begin{equation}\label{distance-S}
 \frac{\tau(m)}2\norm{u_m-\wm}_2^2
       \leq\Sg(u_m)-\Sg(\wm),
\end{equation}
which proves the second inequality in \eqref{general-comparison}.

Assume now \eqref{root-profile}, and write $z_m=u_m/\sqrt m$ and $\zeta_m=\wm/\sqrt m$. The family $(z_m)$ is bounded in $H^1(\R^N)$, and $z_m-\zeta_m\to0$ in $L^2(\R^N)$ by \eqref{general-comparison}, because $\tau(m)\to\infty$. Hence $z_m\rightharpoonup z_0$ in $H^1(\R^N)$.

Write $M_m=\max\{u_m,\wm\}$, so that $\norm{M_m}_2^2\leq\norm{u_m}_2^2+\norm{\wm}_2^2=2m$ and $q(M_m)$ is controlled by $q(u_m)+q(\wm)\leq(R+c_0)m$. By the mean value theorem and \eqref{f-bounds},
\[
 |F(x,u_m)-F(x,\wm)|\leq\Bigl(LM_m+C_f\bigl(M_m^{p-1}+M_m^{2^*-1}\bigr)\Bigr)|u_m-\wm| .
\]
The Cauchy--Schwarz inequality gives $\int_{\R^N}LM_m|u_m-\wm|\dx\leq L\sqrt{2m}\,\norm{u_m-\wm}_2$, and the H\"older inequality with exponents $\frac{s}{s-1}$ and $s$, $s\in\{p,2^*\}$, together with the Sobolev embedding gives $\int_{\R^N}M_m^{s-1}|u_m-\wm|\dx\leq\norm{M_m}_s^{s-1}\norm{u_m-\wm}_s\leq Cm^{s/2}$. Hence
\begin{equation}\label{F-difference}
 |\F(u_m)-\F(\wm)|
 \leq L\sqrt{2m}\,\norm{u_m-\wm}_2
          +C\bigl(m^{p/2}+m^{2^*/2}\bigr)=o(m),
\end{equation}
because $\norm{u_m-\wm}_2=O\bigl(\sqrt m\,\tau(m)^{-1/2}\bigr)$ by \eqref{general-comparison} and $p>2$.

By \eqref{energy-comparison},
\[
 q(z_m)\leq q(\zeta_m)+o(1)\longrightarrow q(z_0).
\]
Together with the weak convergence, this gives $z_m\to z_0$ strongly in $H^1(\R^N)$. Inserting this and \eqref{F-difference} into \eqref{energy-comparison} we obtain $\Sg(u_m)-\Sg(\wm)=o(m)$, and then \eqref{distance-S} gives the improved distance estimate.

It remains to expand the energy. Since $|a(x)|\leq L$ and $F(x,t)/t^2\to a(x)/2$ as $t\to0^+$, dominated convergence gives
\[
 \frac1m\int_{\R^N}F(x,\sqrt m\,z_0)\dx
       \longrightarrow\frac12\int_{\R^N}a(x)z_0^2\dx,
\]
and the growth bound together with $z_m\to z_0$ in $H^1(\R^N)$ yields $m^{-1}\bigl(\F(\sqrt m\,z_m)-\F(\sqrt m\,z_0)\bigr)\to0$. Thus $\F(u_m)=\frac m2\int_{\R^N}a(x)z_0^2\dx+o(m)$. Since also $Q(u_m)=mQ(z_0)+o(m)$ and $\Sg(u_m)=\Sg(\wm)+o(m)$, we obtain the expansion of $e(m)$ in \eqref{profile-conclusion}.
\end{proof}

\section{Sums of singular terms}\label{sec:sums}

In this section we give conditions, stated directly in terms of spatial coefficients and scalar functions, under which \eqref{G1}--\eqref{G3} hold. The coefficients need not have the same support, and the singular terms need not be powers.

\begin{proposition}\label{sums}
Let
\begin{equation}\label{sum-g}
 g(x,t)=\sum_{j=1}^k A_j(x)g_j(t),
\end{equation}
where, for every $j=1,\ldots,k$,
\begin{enumerate}[label=(\roman*),leftmargin=*,itemsep=3pt]
 \item $A_j\geq0$, $A_j\not\equiv0$, $A_j\in C^{0,\alpha}_{\mathrm{loc}}(\R^N)$, and there is $\gamma_j>0$ such that
 \[
  \phi_j\coloneqq A_j^{1/(\gamma_j+2)}\in H^1(\R^N);
 \]
 \item $g_j\in C^1((0,\infty))$ is comparable with the power $t^{-\gamma_j-1}$, that is, there are $c_j,C_j>0$ such that
 \begin{equation}\label{hj-comparable}
  c_jt^{-\gamma_j-1}\leq g_j(t)\leq C_jt^{-\gamma_j-1}
             \qquad(t>0);
 \end{equation}
 \item the elasticity of $g_j$ is bounded: there are $0<\gamma_j^-\leq\gamma_j^+$ such that
 \begin{equation}\label{hj-slope}
  (1+\gamma_j^-)g_j(t)\leq-tg_j'(t)
               \leq(1+\gamma_j^+)g_j(t)\qquad(t>0).
 \end{equation}
\end{enumerate}
Then \eqref{G1}--\eqref{G3} hold with $\gamma_-=\min_j\gamma_j^-$, $\gamma_+=\max_j\gamma_j^+$ and any $\tau_0>0$.
\end{proposition}

Condition (i) is the analogue of $\A^{1/(\gamma+2)}\in H^1(\R^N)$ for each term separately, (ii) fixes the order of each singularity, and (iii) is condition \eqref{G2} for each term. Note that (ii) and (iii) force $\gamma_j^-\leq\gamma_j\leq\gamma_j^+$.

\begin{proof}
Condition \eqref{G1} is clear, and \eqref{G2} follows by summing \eqref{hj-slope}. Write $\beta_j=\gamma_j+2$, so that $A_j=\phi_j^{\beta_j}$.

\emph{Bounds for the profiles.} We claim that
\begin{equation}\label{sum-root-bound}
 \max_{1\leq j\leq k}c_j^{1/\beta_j}\tau^{-1/\beta_j}\phi_j
 \leq w_\tau
 \leq\sum_{j=1}^k C_j^{1/\beta_j}\tau^{-1/\beta_j}\phi_j .
\end{equation}
The lower bound follows from $\tau w_\tau=g(x,w_\tau)\geq A_jg_j(w_\tau)\geq c_j\phi_j^{\beta_j}w_\tau^{1-\beta_j}$. For the upper bound, let $Z$ denote the right-hand side of \eqref{sum-root-bound}. At a point where $Z>0$, \eqref{hj-comparable} and $\beta_j>1$ give
\[
 \frac{g(x,Z)}{\tau Z}
 \leq\sum_{j=1}^k
     \left(\frac{C_j^{1/\beta_j}\tau^{-1/\beta_j}\phi_j}Z\right)^{\beta_j}
 \leq\sum_{j=1}^k\frac{C_j^{1/\beta_j}\tau^{-1/\beta_j}\phi_j}Z=1,
\]
and since $t\mapsto g(x,t)/t$ is decreasing, $w_\tau\leq Z$.

\emph{The profiles as functions of the coefficients.} For $z=(z_1,\ldots,z_k)\in\R^k\setminus\{0\}$ let $\Psi_\tau(z)>0$ be the solution of
\[
 \sum_{i=1}^k |z_i|^{\beta_i}g_i\bigl(\Psi_\tau(z)\bigr)
       =\tau\Psi_\tau(z),
\]
and let $\Psi_\tau(0)=0$. As in Section~\ref{sec:singular}, this solution exists and is unique, and \eqref{sum-root-bound} holds with $\phi_j$ replaced by $|z_j|$. Since $\phi_j\geq0$, we have $w_\tau=\Psi_\tau(\phi_1,\ldots,\phi_k)$. Because $\beta_i>1$, the function $(z,s)\mapsto\sum_i|z_i|^{\beta_i}g_i(s)-\tau s$ is of class $C^1$ on $\R^k\times(0,\infty)$, and by \eqref{hj-slope} its derivative with respect to $s$ at $s=\Psi_\tau(z)$ is at most $-(2+\gamma_-)\tau$. The implicit function theorem gives $\Psi_\tau\in C^1(\R^k\setminus\{0\})$ and, for $z\in[0,\infty)^k\setminus\{0\}$,
\begin{equation}\label{implicit-gradient}
 \partial_{z_j}\Psi_\tau(z)=
 \frac{\beta_jz_j^{\beta_j-1}g_j(\Psi_\tau(z))}
 {\tau-\displaystyle\sum_{i=1}^k
       z_i^{\beta_i}g_i'(\Psi_\tau(z))};
\end{equation}
for general $z\neq0$, $z_i^{\beta_i}$ is replaced by $|z_i|^{\beta_i}$ and $z_j^{\beta_j-1}$ by $|z_j|^{\beta_j-2}z_j$ (equal to $0$ if $z_j=0$). The denominator is at least $(2+\gamma_-)\tau$, so the lower bound in \eqref{sum-root-bound} gives
\begin{equation}\label{Lipschitz-root}
 |\partial_{z_j}\Psi_\tau(z)|
 \leq d_j\tau^{-1/\beta_j}\quad(z\neq0),\qquad
 d_j\coloneqq\frac{\beta_jC_jc_j^{-(\beta_j-1)/\beta_j}}{2+\gamma_-}.
\end{equation}
The bounds in \eqref{sum-root-bound} imply continuity at the origin. Integrating along segments which avoid the origin, and using continuity for the remaining segments, we obtain
\begin{equation}\label{Psi-Lipschitz}
 |\Psi_\tau(z)-\Psi_\tau(\widetilde z)|
 \leq\sum_{j=1}^k d_j\tau^{-1/\beta_j}|z_j-\widetilde z_j|
 \qquad(z,\widetilde z\in\R^k).
\end{equation}

\emph{Regularity of the profiles.} By \eqref{Psi-Lipschitz}, for every $y\in\R^N$,
\[
 \norm{w_\tau(\cdot+y)-w_\tau}_2
 \leq\sum_{j=1}^kd_j\tau^{-1/\beta_j}\norm{\phi_j(\cdot+y)-\phi_j}_2
 \leq|y|\sum_{j=1}^kd_j\tau^{-1/\beta_j}\norm{\nabla\phi_j}_2 .
\]
Since $w_\tau\in L^2(\R^N)$ by \eqref{sum-root-bound}, the characterization of $H^1(\R^N)$ by translations \cite[Proposition~9.3]{Brezis} gives $w_\tau\in H^1(\R^N)$. Applying \eqref{Psi-Lipschitz} to difference quotients in a fixed direction $\nu$ and letting the increment tend to zero, we get $|\partial_\nu w_\tau|\leq\sum_jd_j\tau^{-1/\beta_j}|\nabla\phi_j|$ a.e., and taking a countable dense set of directions,
\begin{equation}\label{gradient-bound}
 |\nabla w_\tau|\leq
       \sum_{j=1}^k d_j\tau^{-1/\beta_j}|\nabla\phi_j|
       \qquad\text{a.e. in }\R^N.
\end{equation}
We also record the chain rule. The functions $\phi_j$ are continuous and $\Omega=\{(\phi_1,\ldots,\phi_k)\neq0\}$ is open. On a compact subset of $\Omega$ the vector $(\phi_1,\ldots,\phi_k)$ takes values in a compact subset of $\R^k\setminus\{0\}$, where $\Psi_\tau$ is of class $C^1$. Hence
\begin{equation}\label{chain-rule}
 \nabla w_\tau=\sum_{j=1}^k\partial_{z_j}\Psi_\tau(\phi_1,\ldots,\phi_k)\nabla\phi_j
 \ \ \text{a.e. in }\Omega,
 \qquad \nabla w_\tau=0\ \ \text{a.e. in }\R^N\setminus\Omega,
\end{equation}
the second identity because $w_\tau=0$ outside $\Omega$. For chain rules with general Lipschitz maps of several variables see \cite{AD}.

\emph{Condition \eqref{G3}.} By \eqref{sum-root-bound} and \eqref{gradient-bound}, with a constant independent of $\tau$,
\[
 \norm{w_\tau}_{H^1}^2
 \leq C\sum_{j=1}^k\tau^{-2/\beta_j}\norm{\phi_j}_{H^1}^2,
 \qquad
 \norm{w_\tau}_2^2
 \geq c_j^{2/\beta_j}\tau^{-2/\beta_j}\norm{\phi_j}_2^2
 \quad\text{for each }j.
\]
Dividing each summand of the first inequality by the corresponding lower bound in the second one, we obtain a bound for $\norm{w_\tau}_{H^1}/\norm{w_\tau}_2$ which does not depend on $\tau$.
\end{proof}

\section{Small-mass asymptotics}\label{sec:asymptotics}

In this section we verify condition \eqref{root-profile} for singular terms which behave like powers near $t=0$, and we compute the limiting profile. It turns out that only the strongest singularity survives in the limit.

\begin{theorem}\label{sum-asymptotic}
Assume \textup{(V)}, \eqref{F1}--\eqref{F2} and the hypotheses of Proposition~\ref{sums}. Suppose, in addition, that each $g_j$ behaves like a power near zero:
\begin{equation}\label{hj-asymptotic}
 \lim_{t\to0^+}t^{\gamma_j+1}g_j(t)=\ell_j\in(0,\infty),
 \qquad
 \lim_{t\to0^+}\frac{-tg_j'(t)}{g_j(t)}=\gamma_j+1
 \qquad(j=1,\ldots,k).
\end{equation}
Let $\gamma_*=\max_j\gamma_j$ be the strongest singularity, $I_*=\{j:\ \gamma_j=\gamma_*\}$ the set of indices which realize it, and
\[
 A_*=\sum_{j\in I_*}\ell_jA_j,\qquad
 \phi_*=A_*^{1/(\gamma_*+2)},\qquad
 K_*=\norm{\phi_*}_2^2,\qquad z_*=\frac{\phi_*}{\sqrt{K_*}}.
\]
Then $\phi_*\in H^1(\R^N)$ and, as $m\to0^+$,
\begin{align}\label{sum-asymptotic-formulas}
 &\frac{\wm}{\sqrt m}\longrightarrow z_*,
 \qquad \frac{u_m}{\sqrt m}\longrightarrow z_*
       \qquad\text{strongly in }H^1(\R^N),\\
 &\tau(m)\sim (K_*/m)^{(\gamma_*+2)/2},\qquad
   \lambda_m\sim (K_*/m)^{(\gamma_*+2)/2},\notag\\
 &e(m)\sim\frac{K_*^{(\gamma_*+2)/2}}{\gamma_*}m^{-\gamma_*/2},\notag\\
 &e(m)=\Sg(\wm)+\frac m2Q_a(z_*)+o(m),\notag
\end{align}
where $Q_a$ is defined in \eqref{Qa}.
\end{theorem}

\begin{proof}
Write $\beta_*=\gamma_*+2$ and $t_\tau=\tau^{-1/\beta_*}$. The map $(z_j)_{j\in I_*}\mapsto\bigl(\sum_{j\in I_*}\ell_j|z_j|^{\beta_*}\bigr)^{1/\beta_*}$ is Lipschitz and vanishes at zero, so $\phi_*\in H^1(\R^N)$ by the translation argument used in the proof of Proposition~\ref{sums}. We claim that
\begin{equation}\label{root-scaled-convergence}
 \frac{w_\tau}{t_\tau}\longrightarrow\phi_*
             \qquad\text{strongly in }H^1(\R^N)
             \text{ as }\tau\to\infty.
\end{equation}

\emph{Convergence in $L^2$.} By \eqref{sum-root-bound}, $w_\tau/t_\tau$ is bounded by a fixed multiple of $\sum_j\phi_j$ for $\tau\geq1$, and at points where $A_*>0$ it is also bounded away from zero. Divide the equation $g(x,w_\tau)=\tau w_\tau$ by $\tau w_\tau$. The terms with $\gamma_j<\gamma_*$ tend to zero, since they contain the factor $\tau^{\beta_j/\beta_*-1}$, while \eqref{hj-asymptotic} shows that every accumulation point $y>0$ of $w_\tau/t_\tau$ satisfies
\[
 1=\sum_{j\in I_*}\ell_jA_jy^{-\beta_*}
      =A_*y^{-\beta_*}.
\]
Hence $w_\tau/t_\tau\to\phi_*$ at every point where $A_*>0$. Where $A_*=0$, the upper bound in \eqref{sum-root-bound} gives the same conclusion. Dominated convergence yields convergence in $L^2(\R^N)$.

\emph{Convergence of the gradients.} On $\{A_*>0\}$ put
\[
 \alpha_{j,\tau}
   =\frac{A_jg_j(w_\tau)}{\tau w_\tau},\qquad\text{so that}\qquad
 \sum_{j=1}^k\alpha_{j,\tau}=1.
\]
For $j\in I_*$ we have $\alpha_{j,\tau}\to\ell_jA_j/A_*$, and for $j\notin I_*$ we have $\alpha_{j,\tau}\to0$. Therefore
\[
 \frac{\tau-\sum_jA_jg_j'(w_\tau)}{\tau}
 =1+\sum_{j=1}^k
       \frac{-w_\tau g_j'(w_\tau)}{g_j(w_\tau)}\alpha_{j,\tau}
 \longrightarrow\beta_*.
\]
Using \eqref{implicit-gradient}, for $j\in I_*$ we obtain
\[
 \frac1{t_\tau}\partial_{z_j}\Psi_\tau(\phi_1,\ldots,\phi_k)
 \longrightarrow
       \ell_j\phi_j^{\beta_*-1}\phi_*^{1-\beta_*},
\]
which is exactly the coefficient of $\nabla\phi_j$ in $\nabla\phi_*$. For $j\notin I_*$, \eqref{Lipschitz-root} gives the bound $d_j\tau^{1/\beta_*-1/\beta_j}\to0$. All these coefficients are uniformly bounded. On $\{A_*=0\}$ all $\phi_j$ with $j\in I_*$ vanish, and so do their gradients a.e.; the remaining terms tend to zero by the same estimate. Identity \eqref{chain-rule} and estimate \eqref{gradient-bound} now give
\[
 \nabla(w_\tau/t_\tau)\longrightarrow\nabla\phi_*\ \ \text{a.e.},
 \qquad
 |\nabla(w_\tau/t_\tau)|\leq C\sum_{j=1}^k|\nabla\phi_j|
 \quad(\tau\geq1),
\]
and dominated convergence proves \eqref{root-scaled-convergence}.

\emph{Consequences.} From \eqref{root-scaled-convergence},
\[
 \norm{w_\tau}_2^2\sim K_*\tau^{-2/\beta_*},\qquad
 \tau(m)\sim (K_*/m)^{(\gamma_*+2)/2},\qquad
 \frac{\wm}{\sqrt m}\longrightarrow z_*
                    \ \text{ in }H^1(\R^N).
\]
Theorem~\ref{comparison} now gives the convergence of $u_m/\sqrt m$ and the last line of \eqref{sum-asymptotic-formulas}.

\emph{The singular energy.} Let $H_j(t)=\int_t^\infty g_j(s)\ds$. By \eqref{hj-asymptotic}, $H_j(t)\sim\ell_jt^{-\gamma_j}/\gamma_j$ as $t\to0^+$. For $j\in I_*$, the functions $t_\tau^{\gamma_*}A_jH_j(w_\tau)$ converge pointwise to $\ell_jA_j\phi_*^{-\gamma_*}/\gamma_*$ (equal to zero where $A_j=0$), and by \eqref{sum-root-bound} and \eqref{hj-comparable} they are dominated by a fixed multiple of $\phi_j^2$. For $j\notin I_*$,
\[
 \int_{\R^N}A_jH_j(w_\tau)\dx
 \leq C\tau^{\gamma_j/(\gamma_j+2)}\norm{\phi_j}_2^2
 =o\bigl(\tau^{\gamma_*/(\gamma_*+2)}\bigr).
\]
Consequently,
\[
 \tau^{-\gamma_*/\beta_*}\Sg(w_\tau)
 \longrightarrow
 \frac1{\gamma_*}\int_{\R^N}A_*\phi_*^{-\gamma_*}\dx
 =\frac{K_*}{\gamma_*}.
\]
Combined with the asymptotics of $\tau(m)$ and with \eqref{general-comparison}, this gives the asymptotic formula for $e(m)$ in \eqref{sum-asymptotic-formulas}.

\emph{The frequency.} By convexity of $e$ and \eqref{e-derivative}, for fixed $\varepsilon\in(0,1)$ and small $m$,
\[
 \frac{2\bigl(e(m)-e((1+\varepsilon)m)\bigr)}{\varepsilon m}
 \leq\lambda_m
 \leq
 \frac{2\bigl(e((1-\varepsilon)m)-e(m)\bigr)}{\varepsilon m}.
\]
Divide by $(K_*/m)^{(\gamma_*+2)/2}$, let $m\to0^+$, and then let $\varepsilon\to0^+$. Both the lower and the upper limit are equal to $1$, so $\lambda_m\sim (K_*/m)^{(\gamma_*+2)/2}$.
\end{proof}

\begin{proof}[Proof of Corollary~\ref{power}]
For $g(x,t)=\A(x)t^{-\gamma-1}$ all objects are explicit:
\[
 H(x,t)=\frac{\A(x)}{\gamma}t^{-\gamma},\qquad
 w_\tau=\tau^{-1/(\gamma+2)}\phi,\qquad
 \tau(m)=(K/m)^{(\gamma+2)/2},\qquad
 \wm=\sqrt m\,z_0 .
\]
Thus \eqref{G1}--\eqref{G3} hold with $\gamma_-=\gamma_+=\gamma$ and $c_0=q(z_0)$, and \eqref{root-profile} holds trivially. Theorems~\ref{main}--\ref{comparison} apply and give
\[
 \Sg(\wm)=\frac{K^{(\gamma+2)/2}}{\gamma}m^{-\gamma/2},\qquad
 \Sg(u_m)-\Sg(\wm)=o(m),
\]
which proves the assertions about the profile and the energy; the estimate $\norm{u_m/\sqrt m-z_0}_2=o(\tau(m)^{-1/2})=o(m^{(\gamma+2)/4})$ follows from \eqref{profile-conclusion}. For the frequency we use the identity $\Dg=\gamma\Sg$, valid in this case, and $\tau(m)=\Dg(\wm)/m$ from \eqref{root-energy}. Testing \eqref{weak} with $u_m$ we get
\begin{align*}
 \lambda_m-\tau(m)
 &=\frac{\Dg(u_m)-\Dg(\wm)}m
   +\frac1m\int_{\R^N}f(x,u_m)u_m\dx-\frac{Q(u_m)}m\\
 &=\frac{\gamma}{m}\bigl(\Sg(u_m)-\Sg(\wm)\bigr)
   +\int_{\R^N}a(x)z_0^2\dx-Q(z_0)+o(1)
 =-Q_a(z_0)+o(1).
\end{align*}
The limit of the integral containing $f$ follows from \eqref{F2} and $u_m/\sqrt m\to z_0$ in $H^1(\R^N)$, as for $\F$ in the proof of Theorem~\ref{comparison}.
\end{proof}

\begin{remark}\label{asymptotic-scope}
For a sum of different singular powers, $\Sg(\wm)$ may contain terms of order between $m^{-\gamma_*/2}$ and $m$. The last line of \eqref{sum-asymptotic-formulas} keeps this entire algebraic energy; in general it cannot be replaced by $K_*^{(\gamma_*+2)/2}m^{-\gamma_*/2}/\gamma_*+mQ_a(z_*)/2+o(m)$. Similarly, the constant correction $-Q_a(z_0)$ of the frequency in Corollary~\ref{power} relies on the identity $\Dg=\gamma\Sg$, which is not available for general $g$.
\end{remark}

\section{Examples}\label{sec:examples}

\begin{example}[Regular nonlinearities]\label{ex:regular}
Assumptions \eqref{F1}--\eqref{F2} are satisfied by
\[
 f(x,t)=\mathcal B_0(x)t+\sum_{i=1}^{n}\mathcal B_i(x)t^{\sigma_i-1},
 \qquad 2<\sigma_i\leq2^*,
\]
with real-valued $\mathcal B_0,\mathcal B_i\in L^\infty(\R^N)\cap C^{0,\alpha}_{\mathrm{loc}}(\R^N)$ of arbitrary sign, and by
\[
 f(x,t)=\mathcal B(x)t^{2^*-1}\bigl(2+\sin(\log(1+t))\bigr),
\]
whose derivative is bounded by a constant times $t^{2^*-2}$. These examples may be combined with any singular term from Proposition~\ref{sums}.
\end{example}

\begin{example}[Nonhomogeneous singularities]\label{nonpower}
Let $\gamma_j>0$, $0<\varepsilon_j<4\gamma_j$, and
\[
 g_j(t)=t^{-\gamma_j-1}
             \left(1+\frac{\varepsilon_j t}{1+t}\right).
\]
Then $t^{-\gamma_j-1}\leq g_j(t)\leq(1+\varepsilon_j)t^{-\gamma_j-1}$ and
\[
 -\frac{tg_j'(t)}{g_j(t)}
 =\gamma_j+1-
   \frac{\varepsilon_jt}{(1+t)(1+t+\varepsilon_jt)}
 \in\bigl[\gamma_j+1-\varepsilon_j/4,\ \gamma_j+1\bigr].
\]
Thus Proposition~\ref{sums} applies, and since both limits in \eqref{hj-asymptotic} exist with $\ell_j=1$, so does Theorem~\ref{sum-asymptotic}. For instance, take nonnegative, nonzero $\phi_1,\phi_2\in C_c^\infty(\R^N)$ with disjoint supports, $\gamma_1>\gamma_2>0$, and $A_j=\phi_j^{\gamma_j+2}$. Then the limiting profile is $\phi_1/\norm{\phi_1}_2$, although the equation contains both singular terms and every $u_m$ is positive on the whole of $\R^N$.
\end{example}

\begin{example}[An oscillating singularity]
Let $\gamma>0$, $0<\varepsilon<\min\{1,\gamma\}$, and
\[
 g_1(t)=t^{-\gamma-1}\bigl(2+\varepsilon\sin(\log t)\bigr).
\]
Then $g_1$ is comparable with $t^{-\gamma-1}$, and since $-tg_1'(t)/g_1(t)=\gamma+1-\varepsilon\cos(\log t)/(2+\varepsilon\sin(\log t))$ and $\max_{y\in\R}|\varepsilon\cos y/(2+\varepsilon\sin y)|=\varepsilon/\sqrt{4-\varepsilon^2}$,
\[
 \gamma+1-\frac{\varepsilon}{\sqrt{4-\varepsilon^2}}
 \leq-\frac{tg_1'(t)}{g_1(t)}
 \leq\gamma+1+\frac{\varepsilon}{\sqrt{4-\varepsilon^2}}.
\]
The lower bound exceeds $1$, because $\varepsilon/\sqrt{4-\varepsilon^2}<\varepsilon<\gamma$. Hence Proposition~\ref{sums}, Theorems~\ref{main} and~\ref{mass-curve}, and the first part of Theorem~\ref{comparison} apply to $g(x,t)=A(x)g_1(t)$, whenever $A\geq0$, $A\not\equiv0$, $A\in C^{0,\alpha}_{\mathrm{loc}}(\R^N)$ and $A^{1/(\gamma+2)}\in H^1(\R^N)$. The limits in \eqref{hj-asymptotic} do not exist, so this example is covered by the existence theory without any asymptotic homogeneity.
\end{example}

\begin{example}
Taking $f(x,t)=\mathcal B(x)t^{2^*-1}$ and $g(x,t)=\A(x)t^{-\gamma-1}$ we obtain
\[
 -\Delta u+(V+\lambda)u
     =\mathcal B(x)u^{2^*-1}+\A(x)u^{-\gamma-1}.
\]
Corollary~\ref{power} applies for every $\gamma>0$, with $a=0$, provided $V,\mathcal B\in L^\infty(\R^N)\cap C^{0,\alpha}_{\mathrm{loc}}(\R^N)$, $0\leq\A\in C^{0,\alpha}_{\mathrm{loc}}(\R^N)$, $\A\not\equiv0$ and $\A^{1/(\gamma+2)}\in H^1(\R^N)$. The choice $\gamma=2^*$ gives the inverse power appearing in the Einstein--scalar field Lichnerowicz equations \cite{PremoselliCVPD, Hebey2008}; here this equation appears as a special case of the normalized Schr\"odinger problem.

For $\phi(x)=e^{-|x|^2}$ and $\A=\phi^{\gamma+2}$ we have $\phi\in H^1(\R^N)$, whereas $\Delta\phi/\phi=4|x|^2-2N$ is unbounded. If $V=0$, then $a=0$ gives $Q_a(z_0)=\norm{\nabla z_0}_2^2=N$, $K=(\pi/2)^{N/2}$, and
\[
 \lambda_m=(K/m)^{(\gamma+2)/2}-N+o(1).
\]
\end{example}

\begin{remark}[The integrability condition on the coefficient]\label{integrability}
For a single inverse power, the condition $\A^{1/(\gamma+2)}\in L^2(\R^N)$ is necessary for the existence of a nonnegative $u\in L^2(\R^N)$ with finite singular energy. Indeed, H\"older's inequality 
\[
 \int_{\R^N}\A^{2/(\gamma+2)}\dx
 \leq\left(\int_{\R^N}\A u^{-\gamma}\dx\right)^{2/(\gamma+2)}
       \left(\int_{\R^N}u^2\dx\right)^{\gamma/(\gamma+2)}.
\]
In particular, a positive constant $\A$ is incompatible with finite mass and finite singular energy on $\R^N$. 
For the weak singularity $u^{-r}$, $0<r<1$, the corresponding condition $h\in L^{2/(1+r)}(\R^N)$ (together with $h\in L^2(\R^N)$) is sufficient for the existence of a unique positive finite-energy solution of $-\Delta u+a(x)u=h(x)u^{-r}$ in $\R^N$, provided $a$ is bounded away from zero outside a ball; see \cite{AGM}.
A sharpness result of the same nature for Lichnerowicz equations is proved in \cite{BDS}. For Dirichlet problems, solvability in $H^1_0$ is characterized by the existence of a function with finite singular energy; see \cite{Sun2013}.
\end{remark}

\section*{Acknowledgments}
Bartosz Bieganowski was partly supported by the National Science Centre, Poland (Grant No. 2022/47/D/ST1/00487).

\textbf{Competing interests.} The authors have no competing interests to declare that are relevant to the content of this article.

\textbf{Data availability.} Not applicable.

\textbf{AI statement.} The authors used AI tools (Anthropic Claude, OpenAI ChatGPT) to assist with manuscript editing and final verification of the mathematical arguments developed by the authors. The authors take full responsibility for the mathematical correctness and final content of the manuscript.

\bibliographystyle{abbrv}
\bibliography{Bibliography_12.2026}

\end{document}